\documentclass[a4paper,12pt]{amsart}
	
\usepackage{fullpage}
\usepackage{amsfonts}
\usepackage{amssymb,amsthm,amsmath,color}
\usepackage{array}
\usepackage{mathrsfs}
\usepackage{dsfont}
\usepackage{lmodern}
\usepackage{bbm}
\usepackage{hyperref}
\usepackage{graphicx}
\usepackage[utf8]{inputenc}  
\usepackage[T1]{fontenc} 
\usepackage{stmaryrd}  
\usepackage{tikz}
\usepackage{tkz-euclide}
\usepackage[backend=biber]{biblatex}
\numberwithin{equation}{section}

\DeclareMathAlphabet{\mathbbo}{U}{bbold}{m}{n}

\newtheorem{theorem}{Theorem}[section]
\newtheorem{conj}[theorem]{Conjecture}

\newtheorem{lem}[theorem]{Lemma}
\newtheorem{defi}[theorem]{Definition}

\newenvironment{rmq}{\stepcounter{theorem}\noindent\textbf{Remark \thetheorem}.}{}

\newcommand{\N}{\mathbb N}
\newcommand{\Z}{\mathbb Z}
\newcommand{\R}{\mathbb R}

\newcommand{\dd}{\text{d}}
\renewcommand{\mod}{\,\mathrm{mod}\,}

\renewcommand{\mod}{\,\mathrm{mod}\,}

\begin{document}

\title{Sidon sets in primes}

\author{A. Bailleul}
\address{ENS Paris-Saclay, Centre Borelli, UMR 9010, 91190 Gif-sur-Yvette, France}
\email{alexandre.bailleul@ens-paris-saclay.fr}

\author{R. Riblet}
\address{ENS Paris-Saclay, Centre Borelli, UMR 9010, 91190 Gif-sur-Yvette, France}
\email{robin.riblet@ens-paris-saclay.fr}

    \maketitle

\begin{abstract}
We obtain a lower bound and an upper bound on the cardinality of the largest Sidon subset in the first $n$ primes. The upper bound improves by a $\sqrt{e^{\gamma} \log \log n}$ factor on the classical upper bound of Erd\"{o}s-Tur\'{a}n corresponding to the square root of the diameter. The lower bound improves by a multiplicative constant the bound previously obtained by the two authors for the largest Sidon subset of a set of $n$ integers, and can be improved further by assuming conjectures on the distribution of primes.

We also study the more general problem of the largest Sidon set contained in $n$ consecutive primes and of the growth of the counting function of an infinite Sidon set of primes.
\end{abstract}
		
\section{Introduction}

A Sidon set, also called a $B_2$-set, is a subset of an abelian
semigroup containing no non-trivial solution to the equation
$x+y=z+t$. In other words, all sums of two elements are distinct,
up to the order of the summands. Sidon sets were first studied
by Simon Sidon \cite{Simon_Sidon} in connection with Fourier
series, and have since been extensively studied in additive
number theory and combinatorics (see \cite{HalberstamRoth}
and \cite{OBryant}).

For any finite set $E$ of integers, we denote by $S(E)$ the maximal
cardinality of a Sidon subset of $E$. One of the first questions
investigated by Sidon was the size of the largest Sidon subset
of $\llbracket 1,n\rrbracket$. The celebrated construction of
Singer \cite{Singer}, as well as the constructions of Erd\H{o}s
\cite{ErdosTuran}, Chowla \cite{Chowla} and Bose \cite{Bose},
yield the following lower bound:
\begin{equation}
    \liminf_{n\to+\infty}
    \frac{S(\llbracket 1,n\rrbracket)}{\sqrt{n}}
    \geqslant 1.
\end{equation}
For the upper bound, Erd\H{o}s and Tur\'an \cite{ErdosTuran}
proved that
$$S(\llbracket 1,n\rrbracket)
  \leqslant \sqrt{n}+O(n^{1/4}).$$
This was later sharpened by Lindstr\"om
\cite{Lindstrom_ameliore_E-T}, who proved that
$$S(\llbracket 1,n\rrbracket)
  < \sqrt{n}+n^{1/4}+1.$$
In 2025, Carter, Hunter and O'Bryant
\cite{OBryantCarterHunter} improved this upper bound to
$$S(\llbracket 1,n\rrbracket)
  \leqslant \sqrt{n}+0.98183n^{1/4}+O(1).$$
Very recently, Carter, O'Bryant and Tao \cite{CarterOBryantTao}
further improved this bound by obtaining
$$S(\llbracket 1,n\rrbracket)
  \leqslant \sqrt{n}+0.945n^{1/4}+0.447.$$
In particular, we have
\begin{equation}
    S(\llbracket 1,n\rrbracket)
    \underset{n\to+\infty}{\sim}\sqrt{n}.
\end{equation}

It is natural to ask what happens for ambient sets other than
intervals. Erd\H{o}s conjectured that intervals of integers
are asymptotically the least favorable ambient sets in which
to find large Sidon subsets. More precisely, if we define
$$F(n)=\min_{\substack{E\subseteq\N\\ |E|=n}}S(E),$$
then his conjecture states that
$$F(n)\underset{n\to+\infty}{\sim}\sqrt{n}.$$
The upper bound follows immediately from Erd\H{o}s and
Tur\'an's result. As for the lower bound, Mian and Chowla
\cite{MianChowla} proved that $F(n)\gg n^{1/3}$.
This bound was improved thirty years later by Koml\'os,
Sulyok and Szemer\'edi \cite{Sulyok}, who obtained the correct
order of magnitude, namely
$$F(n)\geqslant (0.0000305+o(1))\sqrt{n}.$$
Using the same general proof structure but incorporating
Singer's construction, Abbott \cite{Abbott} further improved
this lower bound to
$$F(n)\geqslant (0.0805+o(1))\sqrt{n}.$$
In a recent paper \cite{BailleulRiblet}, the two authors
improved this bound by proving that
\begin{equation}\label{eq:previousResult}
    F(n)\geqslant
    \left(\frac{1}{3\sqrt{3}}+o(1)\right)\sqrt{n}.
\end{equation}
Moreover, this result was extended to arbitrary finite subsets
of $\R^N$, uniformly in the dimension $N$.

Despite these general results, little is known about the size
of the largest Sidon subset of specific sets of integers.
For arithmetic progressions, the result for intervals extends
immediately by the invariance of Sidon's equation under
injective affine transformations. For the union of two disjoint
intervals $I_1$ and $I_2$, the second author \cite{Robin}
proved that
$$
(0.876+o(1))\sqrt{n}
\leqslant S(I_1\sqcup I_2)
\leqslant (1+o(1))\sqrt{n},
$$
where $n=|I_1\sqcup I_2|$.

Another natural example is provided by the squares.
Alon and Erd\H{o}s \cite{AlonErdos} proved that, for every
$\varepsilon>0$,
$$
n^{2/3-\varepsilon}
\ll_\varepsilon S(\{1^2,2^2,\dots,n^2\})
\ll \frac{n}{(\log n)^{1/4}}.
$$
The lower bound was later improved by Lefmann and Thiele
\cite[Section 6]{LefmannThiele}, who obtained
$$S(\{1^2,2^2,\dots,n^2\})\gg n^{2/3}.$$
Very recently, Croot, Mao, Pohoata, Sheffer and Yip
\cite{CrootMaoPohoataShefferYip} established a stronger
upper bound, namely
$$
S(\{1^2,2^2,\dots,n^2\})
\leqslant n\exp\left(-c\frac{\log n}{\log\log n}\right)
$$
for some absolute constant $c>0$.
In particular, the lower bound for the squares is already
much larger than the one given by \eqref{eq:previousResult}.
More generally, Erd\H{o}s asked whether there exists a
non-constant polynomial $P\in\Z[X]$ such that the set of its
values at the positive integers is a Sidon set.
In particular, it is conjectured that the set
$\{n^5\mid n\geqslant 1\}$ is itself a Sidon set
(see \cite{Erdos324}).

In the present paper, we investigate another natural ambient
set, namely the set of prime numbers. Let $(p_n)_{n\geqslant 1}$
be the increasing sequence of the primes and, for any positive
integers $n$ and $k$, define
$$S_k(n)=S(\{p_k,\dots,p_{k+n-1}\}).$$
We simply write $S(n)=S_1(n)$ for the maximal cardinality
of a Sidon subset of the first $n$ primes.

A straightforward averaging argument, consisting in translating
a large finite Sidon set and counting how many of its elements
are prime, yields
$$S(n)\gg\sqrt{\frac{n}{\log n}}.$$
Such an approach was recently used by Soltanmurat
\cite{Soltanmurat} in combination with a construction of Ruzsa.
However, the general result of Koml\'os, Sulyok and Szemer\'edi
already provides a stronger asymptotic lower bound, since it
guarantees the existence of a Sidon subset of cardinality
$\gg\sqrt{n}$ in any set of $n$ integers.

In view of \eqref{eq:previousResult}, we immediately have
$$S(n)\geqslant
\left(\frac{1}{3\sqrt{3}}+o(1)\right)\sqrt{n}.$$
On the other hand, since the first $n$ primes are contained
in $\llbracket 1,p_n\rrbracket$ and since, by the prime
number theorem, $p_n\sim n\log n$, the classical upper bound
of Erd\H{o}s and Tur\'an yields
$$S(n)\leqslant (1+o(1))\sqrt{n\log n}.$$
Neither of these bounds takes advantage of the arithmetic
structure of the primes. It is therefore natural to ask
whether both of them can be improved.

Our first main result shows that this is indeed possible.

\medskip
\noindent\textbf{Theorem \ref{thm:Incond}.}
\textit{We have
$$
\left(\frac{\sqrt{2}}{3\sqrt{3}}+o(1)\right)\sqrt{n}
\leqslant S(n)
\leqslant
\frac{e^{-\gamma/2}}{(\log\log n)^{1/2}}
(1+o(1))\sqrt{n\log n},
$$
where $\gamma$ is the Euler--Mascheroni constant.}
\medskip

The upper bound is obtained by adapting the classical small
differences method of Erd\H{o}s and Tur\'an to sets of integers
whose elements are coprime to a suitable product of primes.
For the lower bound, we combine Singer's construction with
classical sieve estimates for pairs of primes. This approach
also allows us to obtain better lower bounds under conjectures
on the distribution of primes. In particular, assuming the
Elliott--Halberstam conjecture, we prove that
$$
S(n)\geqslant
\left(\frac{2}{3\sqrt{3}}+o(1)\right)\sqrt{n}.
$$

We also investigate the more general problem of Sidon subsets
of arbitrary finite sets of primes. Defining
$$
F_{\mathbb{P}}(n)
=\min_{\substack{E\subseteq\mathbb{P}\\ |E|=n}}S(E),
$$
(where $\mathbb{P}$ denotes the set of primes) one might expect that restricting the ambient set to the primes
would allow for an improvement upon \eqref{eq:previousResult}.
Interestingly, as a consequence of the Green--Tao theorem
\cite{GreenTao2008}, we show that
$$F_{\mathbb{P}}(n)=F(n)$$
for every positive integer $n$ (see Theorem
\ref{premiersQuelconques}). Thus, from the point of view of
Erd\H{o}s's conjecture, restricting ourselves to arbitrary
finite sets of primes does not make the problem any easier.

The situation is somewhat different when considering sets of
consecutive primes. It follows from a result of Banks,
Freiberg and Turnage-Butterbaugh \cite{banks} that, for every
positive integer $n$,
$$
\limsup_{k\to+\infty} S_k(n)
=\max_{k\geqslant 1}S_k(n)=n.
$$
The question of determining the corresponding minimum and
limit inferior is much more delicate. We show that, under
the Hardy-Littlewood prime tuples conjecture, we have
$$
\liminf_{k\to+\infty}S_k(n)
=\min_{k\geqslant 1}S_k(n)=F(n).
$$

Finally, it is natural to ask how dense an infinite Sidon set
contained in the primes can be. Recall that, in the integers,
the problem of constructing dense infinite Sidon sets is much
more difficult than its finite counterpart. Indeed, Erd\H{o}s
proved that every infinite Sidon set $A\subseteq\N$ satisfies
$$
\liminf_{x\to+\infty}\frac{A(x)}{\sqrt{x}}=0,
$$
where $A(x)=|A\cap\llbracket 1,x\rrbracket|$ denotes the
counting function of $A$.
Nevertheless, he conjectured that, for every $\varepsilon>0$,
there exists an infinite Sidon set $A$ such that
$$A(x)\gg_\varepsilon x^{1/2-\varepsilon}.$$

For a long time, the best known exponent was $1/3$, obtained
by the greedy construction of Mian and Chowla
\cite{MianChowla}. In 1981, Ajtai, Koml\'os and Szemer\'edi
\cite{AjtaiKomlosSzemeredi} improved the corresponding lower
bound to
$$A(x)\gg (x\log x)^{1/3}.$$
It was not until 1998 that Ruzsa \cite{Ruzsa} managed to
overcome the barrier of the exponent $1/3$, by proving the
existence of an infinite Sidon set $A\subseteq\N$ satisfying
$$A(x)=x^{\sqrt{2}-1+o(1)}.$$
An explicit construction achieving the same exponent was
later provided by Cilleruelo \cite{Cilleruelo}.

The analogous question for the primes was recently raised
by Tianyi Ye on MathOverflow \cite{YeMathoverflow}.
More precisely, he asked whether, for every $\varepsilon>0$,
there exists an infinite Sidon set $S\subseteq\mathbb{P}$
such that
$$S(x)\gg_\varepsilon x^{1/2-\varepsilon},$$
and provided a construction satisfying
$$S(x)\gg_\varepsilon x^{2/5-\varepsilon}$$
for every $\varepsilon>0$.

In the final section of this paper, we prove a more general
result showing that any infinite Sidon set of positive
integers can be transferred to the primes without any loss
in the lower growth exponent of its counting function.

\medskip
\noindent\textbf{Theorem \ref{infini}.}
\textit{For every infinite Sidon set $A\subseteq\N$, there
exists an infinite Sidon set $S\subseteq\mathbb{P}$ such that
$$
\liminf_{x\to+\infty}\frac{\log S(x)}{\log x}
=
\liminf_{x\to+\infty}\frac{\log A(x)}{\log x}.
$$}
\medskip

In particular, combining our result with Ruzsa's construction,
we obtain the existence of an infinite Sidon set
$S\subseteq\mathbb{P}$ satisfying
$$S(x)=x^{\sqrt{2}-1+o(1)},$$
thus improving upon Ye's lower bound. More importantly,
our result shows that Erd\H{o}s's conjecture on the growth
of infinite Sidon sets in the integers is equivalent to
its analogue in the prime numbers.

Throughout the paper, $p$ always denotes a prime number.

\section{Sidon subsets in the first primes}

We let $(p_n)_{n \geq 1}$ be the increasing sequence of the primes. Recall that, by the prime number theorem, $p_n \underset{n \to \infty}{\sim} n \log n$.

Recall that, for any finite set $E$ of integers, we denote
by $S(E)$ the maximal cardinality of a Sidon subset of $E$,
and that, for any positive integers $n$ and $k$, we write
\begin{equation}
    S_k(n) = \max \{|S| \mid S \subseteq \{p_k, \dots, p_{k+n-1}\}
    \text{ is a Sidon set}\}.
\end{equation}
We also recall that $S(n)=S_1(n)$ denotes the maximal
cardinality of a Sidon subset of the first $n$ primes.

The main result of this section is the following:

\begin{theorem} \label{thm:Incond}
  We have \begin{equation}
      c\sqrt{n}(1+o(1)) \leq S(n) \leq \frac{e^{-\gamma/2}}{(\log \log n)^{1/2}} \left(1+o(1)\right) \sqrt{n \log n},
  \end{equation} as $n \to \infty$, where $c = \frac{1}{3} \sqrt{\frac{2}{3}} \approx 0.272\dots$ and $\gamma$ is the Euler-Mascheroni constant.
\end{theorem}

The proof is divided in two steps. We start with the upper bound.

\begin{lem} \label{lem:majo}
Let $S \subset \llbracket 1, N \rrbracket$ be a Sidon set such that every element of $S$ is coprime to a given integer $P$. Then $$|S| \lesssim N^{1/2} \left(\frac{\varphi(P)}{P}\right)^{1/2} \left(1+\frac{\sqrt{2} P^{1/2}}{N^{1/4}}\right).$$
\end{lem}

\begin{proof}
We follow the classical "small differences" method of Erd\"{o}s-Tur\'{a}n, with a twist to exploit the fact that elements of S are coprime to P.

We introduce the intervals $I_j = \llbracket j-u+1, j \rrbracket$ for $1 \leq j \leq N+u$, where $u > P$ is a parameter to be fixed later, so that each integer in $\llbracket 1, N \rrbracket$ is contained in exactly $u$ such intervals. Moreover, for every invertible class $i \in \Z/P\Z^{\times}$, let $S_i$ be the set of elements of $S$ which belong to the class $i$ mod $P$. Since each element of $S$ is coprime to $P$, the quantity $\sum_{i \in \Z/P\Z^{\times}} \sum_{j=1}^{N+u} |S_i \cap I_j|$ counts each element of $S$ exactly $u$ times, so we have $$\sum_{i \in \Z/P\Z^{\times}} \sum_{j=1}^{N+u} |S_i \cap I_j| = u|S|.$$ The Cauchy-Schwarz inequality now yields \begin{equation} \label{eq:CS}
    u^2|S|^2 \leq (N+u)\varphi(P) \sum_{i \in \Z/P\Z^{\times}} \sum_{j=1}^{N+u} |S_i \cap I_j|^2.
\end{equation}

Moreover, if $(s_1, s_2) \in (S_i \cap I_j)^2$ then $s_1-s_2 = kP$ for some integer $k$ satisfying $- \frac{u}{P} \leq k \leq \frac{u}{P}$ since $s_1$ and $s_2$ share the same residue class modulo $P$. Also, if $s_1 \neq s_2$, then the pair $\{s_1, s_2\}$ is contained in exactly $u-|k|P$ intervals $I_j$, while each $s \in S$ is contained in $u$ such intervals. Since $S$ is a Sidon set, $(s_1, s_2) \mapsto s_1-s_2$ is injective on $S^2 \setminus \{(s,s) \in S^2\}$, so that \begin{equation} \label{eq:Sidon}
    \sum_{i \in \Z/P\Z^{\times}} \sum_{j=1}^{N+u} |S_i \cap I_j|^2 \leq u|S| + \sum_{0 < |k| \leq \frac{u}{P}} (u-|k|P) \leq u|S| + \frac{u^2}{P}.
\end{equation}

Combining \eqref{eq:CS} and \eqref{eq:Sidon}, we obtain $$|S|^2 \leq \frac{(N+u) \varphi(P)}{u^2}\left(u|S| + \frac{u^2}{P}\right) \leq N \frac{\varphi(P)}{P} \left(1+\frac{u}{N}\right)\left(1+\frac{P|S|}{u}\right).$$

Since $S+S \subset \llbracket 2, 2N \rrbracket$ and $S$ is a Sidon set, it is easily seen that $|S| \leq 2 \sqrt N$. Therefore, we have obtained \begin{equation} \label{eq:borne}
|S|^2 \leq N \frac{\varphi(P)}{P} \left(1+\frac{u}{N}\right)\left(1+\frac{2P\sqrt{N}}{u}\right).\end{equation}

Both terms $\frac{u}{N}$ and $\frac{2P\sqrt{N}}{u}$ are equal for $u = \sqrt{2} N^{3/4} P^{1/2}$, which need not be an integer but picking its integer part yields the result from \eqref{eq:borne}.
\end{proof}

\noindent \textit{Proof of the upper bound in Theorem \ref{thm:Incond}.}\\

Let $S$ be a Sidon subset of $\{p_1, \dots, p_n\}$. Then $S \subset \llbracket 1, N \rrbracket$ with $N = p_n \underset{n \to \infty}{\sim} n \log n$. In order to minimize $\frac{\varphi(P)}{P}$ in Lemma \ref{lem:majo}, it is well-known we need to have $P$ be a product of initial primes. Also, we will need $P = o(N^{1/2})$ as $n \to \infty$. By the prime number theorem, we have $\prod_{p \leq x} p = \exp(x(1+o(1)))$, therefore we set $P = \prod_{p \leq \frac{1}{3} \log N} p = o(N^{1/2})$. By Mertens' third theorem, we also have $$\frac{\varphi(P)}{P} = \prod_{p \leq \frac{1}{3} \log N} \left(1 - \frac{1}{p}\right) = \frac{e^{-\gamma}}{\log \log N} \left(1 + o(1)\right).$$ With this choice of $P$, we consider $S' = S \cap ] \frac{1}{3} \log N, N] \cap \Z_{\geq 0}$, which is a Sidon subset of $\llbracket 1, N \rrbracket$ all of whose elements are coprime to $P$ and with cardinality $|S| + O(\log N)$.

Applying Lemma \ref{lem:majo}, we obtain $$|S'| \leq \sqrt{N} \frac{e^{-\gamma/2}}{(\log \log N)^{1/2}} \left(1+o(1)\right) = \frac{e^{-\gamma/2}}{(\log \log n)^{1/2}} \left(1+o(1)\right) \sqrt{n \log n},$$ which gives the result for $|S|$, and finally for $S(n)$. \hfill \qedsymbol\\

Obtaining the lower bound is more delicate, so let us first explain the overall strategy. We begin by invoking a celebrated construction of Singer which provides a partition of $\Z/M\Z$, where $M=q^2+q+1$ and $q$ is a prime power, into $q+1$ Sidon sets. By an averaging argument, this allows us to reduce the problem to obtaining a lower bound on the number of residue classes modulo $M$ which are represented by a prime $p \leq N$ (Lemma \ref{lem:Singer}). This in turn can be done with classical sieve theory (Lemma \ref{lem:crible}). Using this bound to obtain the correct order of magnitude for $S(n)$ requires us to choose an appropriate prime $q$ in a given interval such that $q^2+q+1$ has sufficiently large prime factors. This is done in Lemma \ref{lem:technique}.\\

Let us first recall the celebrated result of Singer \cite{Singer}.

\begin{theorem} \label{thm:Singer}
  Let $q$ be a prime power. There is a partition of $\Z/(q^2+q+1)\Z$ consisting of $q+1$ Sidon sets.
\end{theorem}

\begin{lem} \label{lem:Singer}
Let $n \geq 2$ and $q$ a prime power such that $M = q^2+q+1 \leq N = p_n$. Then $$S(n) \geq \frac{P_{N, M}}{q+1}$$ where $P_{N, M} = |\{k < M \mid \exists p \leq p_n, p \equiv k \mod M\}|$. 
\end{lem}

\begin{proof}
For each $k < M$, we pick a prime $f(k) \leq N$ such that $f(k) \equiv k \mod M$, if such a prime exists, and $f(k)$ is undefined otherwise. Let $(S_i)_{1 \leq i \leq q+1}$ be a partition of $\Z/M\Z$ consisting of Sidon sets given by Theorem \ref{thm:Singer}. Then it is easily seen that each $f(S_i)$ is a Sidon subset of $\{p_1, \dots, p_n\}$, so that $S(n) \geq |f(S_i)|$ for each $i \in \llbracket 1, q+1 \rrbracket$. Therefore, $$(q+1)S(n) \geq \sum_{i=1}^{q+1} |f(S_i)| = |f(\Z/M\Z)| = P_{N, M}.$$
\end{proof}

The following lemma shows that the quantity $P_{N, M}$ can be controlled by the count of primes whose difference is fixed. In order to state it, define, for any even $h \geq 2$, \begin{equation} \label{eq:paires}
    \mathfrak{S}(h) = 2 C_2 \prod_{p \mid h, p > 2} \frac{p-1}{p-2},
\end{equation} where $$C_2 = \prod_{p > 2} \left(1 - \frac{1}{(p-1)^2}\right) \approx 0.660\dots$$ is the twin prime constant, and $\mathfrak{S}(h) = 0$ for odd $h$.

\begin{lem} \label{lem:crible}
Let $n \geq 2$ and $M \leq N=p_n$. Then we have $$P_{N, M} \geq \pi(N) - 4 \sum_{\underset{jM \text{ even}}{1 \leq j < \frac{N}{M}}} \mathfrak{S}(jM)\frac{N-jM}{(\log(N-jM))^2}(1+o(1)) - \pi(N;M,2).$$
\end{lem}

\begin{proof}
We keep the first two terms in the inclusion-exclusion principle to get \begin{align*}
    P_{N,M} &= \left| \bigcup_{p \leq N} \{k < M \mid p \equiv k \mod M\}\right|\\
            &\geq \sum_{p \leq N} |\{k < M \mid p \equiv k \mod M\}| - \sum_{p_1 < p_2 \leq N} |\{k < M \mid p_1 \equiv p_2 \equiv k \mod M\}|\\
            &= \pi(N) - \sum_{1 \leq j < \frac{N}{M}} \left|\{p \leq N-jM \mid p+jM \text{ is prime}\}\right|,
\end{align*}  since every prime is congruent modulo $M$ to an integer $k < M$.

By \cite[Theorem 3.11, p.117]{HalRic}, we have, uniformly for $h$ even, \begin{equation} \label{eq:Selberg} \left|\{p \leq x \mid p+h \text{ is prime}\}\right| \leq 4 \mathfrak{S}(h) \frac{x}{(\log x)^2}(1+o(1))\end{equation} as $x \to \infty$ (this also follows from Lemma \ref{lem:opera} using the Bombieri-Vinogradov theorem). Therefore, odd primes contribute to the stated sum, and the final term comes from the prime $2$, for which $2+jM$ might be prime for some odd value of $jM$.
\end{proof}

By the prime number theorem, $\pi(N)$ is asymptotic to $\frac{N}{\log N}$, and the Brun-Titchmarsh inequality yields $\pi(N;M,2) \ll \frac{N}{\varphi(M) \log(N/M)}$ so the last term in Lemma \ref{lem:crible} does not contribute to the final bound as long as $\varphi(M) \gg \log N$ and $M=o(N)$ for example. Assuming $\log(N-jM) \asymp \log N$ for each $j$, we are now reduced to carefully choosing the parameter $M$ so that $\sum_{1 \leq j < \frac{N}{M}} \mathfrak{S}(jM)(N-jM) \lesssim C N \log N$, which then implies $P_{N, M} \gtrsim C' \frac{N}{\log N}$, for some constants $C, C' > 0$. Looking at Lemma \ref{lem:Singer}, since $q \approx M^{1/2}$, we will require $M = \lambda \frac{N}{\log N}(1+o(1))$ for some $\lambda > 0$ to obtain a lower bound on $S(n)$ of size $\sqrt{n}$.\\


As a motivation for the following lemma, we remark that Bombieri-Davenport dealt with a similar sum as ours. More precisely, it follows from \cite[(33) p.10]{BomDav} that for an integer $K \geq 1$, $\sum_{1 \leq j < K} \mathfrak{S}(j)(K-j) = \frac{K^2}{2} + O(K(\log K)^2)$, so that, with $K$ close to $\frac{N}{M}$, if we could replace $\mathfrak{S}(jM)$ by $\mathfrak{S}(j)$, we could get the desired bound. That is what the following technical lemma allows us to do.

\begin{lem} \label{lem:technique}
Let $\lambda > 0$ and $\varepsilon \in (0, 1)$. For $n \geq 2$ large enough and $N=p_n$, there exists a prime number $q \in \left[\left(\lambda \frac{N}{\log N}\right)^{1/2}, (1+\varepsilon)\left(\lambda \frac{N}{\log N}\right)^{1/2}\right]$ such that, with $M=q^2+q+1$, we have $$\mathfrak{S}(jM) \leq \mathfrak{S}(j)(1+o(1))$$ as $n \to \infty$, uniformly in $j \geq 1$.
\end{lem}

\begin{proof}
By definition, \begin{equation} \label{eq:majo} \mathfrak{S}(jM) = 2C_2\prod_{\underset{p > 2}{p\mid jM}} \frac{p-1}{p-2} \leq \mathfrak{S}(j) \prod_{\underset{p > 2}{p\mid M}} \frac{p-1}{p-2} \leq \mathfrak{S}(j) \exp\left(\sum_{\underset{p > 2}{p\mid M}} \frac{1}{p-2}\right).\end{equation} Therefore, it suffices to choose $M$ with large prime factors so that the sum on the right is small.\\

Let $Q = \left(\lambda \frac{N}{\log N}\right)^{1/2}$ and $z = 2 \log \log Q$. Let $\mathcal{A}_z = \{q \in [Q, (1+\varepsilon)Q] \text{ prime} \mid \forall p, p \mid M \Rightarrow p > z\}$. If $p$ is a prime divisor of $M=q^2+q+1$, then either $p=3$ or $p \equiv 1 \mod 3$, and in the last case $q$ can only be in two non-zero residue classes mod $p$. By the Chinese remainder theorem, there are exactly $ \prod_{\underset{p \equiv 1 \mod 3}{p \leq z}} (p-3)$ residue classes modulo $P_z = 3\prod_{\underset{p \equiv 1 \mod 3}{p \leq z}} p$ such that if $q$ belongs to one of those, then $M$ has no prime factor smaller than $z$. By the prime number theorem in arithmetic progressions, we have $P_z = \exp\left(\frac{z}{2}(1+o(1))\right) = (\log Q)^{1+o(1)}$, and thus by the Siegel-Walfisz theorem and Mertens' third theorem for the progression $1 \mod 3$, we obtain that \begin{equation} \label{eq:mino} \#\mathcal{A}_z \gg \frac{\varepsilon Q}{\log Q} \frac{\prod_{\underset{p \equiv 1 \mod 3}{p \leq z}} (p-3)}{\varphi(P_z)} = \frac{\varepsilon Q}{2 \log Q} \prod_{\underset{p \equiv 1 \mod 3}{p \leq z}} \left(1 - \frac{2}{p-1}\right) \gg \frac{\varepsilon Q}{(\log Q)(\log z)}.\end{equation}

Averaging the quantity $\sum_{\underset{p > 2}{p\mid M}} \frac{1}{p-2}$ over $\mathcal{A}_z$, we find $$\frac{1}{\#\mathcal{A}_z} \sum_{q \in \mathcal{A}_z} \sum_{\underset{p > 2}{p\mid M}} \frac{1}{p-2} = \frac{1}{\#\mathcal{A}_z} \sum_{p > z} \frac{\#\{q \in \mathcal{A}_z \mid p \mid M\}}{p-2}.$$ To estimate this, we split the sum in three, according to if $z < p \leq Q^{1/2}$, $Q^{1/2} < p \leq Q/2$ or $Q/2 < z \leq (1+\varepsilon)Q$. For the first two sums, we apply the Brun-Titchmarsh inequality and the fact that if $p \mid M$ then $q$ can belong to at most two residue classes mod $p$. More precisely, we find \begin{equation} \label{eq:S1} \sum_{z < p \leq Q^{1/2}} \frac{\#\{q \in \mathcal{A}_z \mid p \mid M\}}{p-2} \ll \sum_{z < p \leq Q^{1/2}} \frac{(1+\varepsilon)Q}{p^2 \log((1+\varepsilon)Q^{1/2})} \ll \frac{Q}{z \log z \log Q},\end{equation} where we used the prime number theorem to obtain $\sum_{p > z} \frac{1}{p^2} \ll \frac{1}{z \log z}$. Using the same two estimate, we obtain for the second sum \begin{equation} \label{eq:S2} \sum_{Q^{1/2} < p \leq Q/2} \frac{\#\{q \in \mathcal{A}_z \mid p \mid M\}}{p-2} \ll \sum_{Q^{1/2} < p \leq Q/2} \frac{(1+\varepsilon)Q}{p^2 \log(2(1+\varepsilon))} \ll \frac{Q}{Q^{1/2} \log Q} = \frac{Q^{1/2}}{\log Q}.\end{equation} Finally, for the third sum, we remark that $M = q^2+q+1 \leq 6Q^2$ since $q \leq 2Q$ and so $M$ can have at most two prime factors $p > Q/2$ (as long as $Q \geq 48$, which is true for $n$ large enough depending on $\lambda$). Therefore, \begin{equation} \label{eq:S3} \sum_{Q/2 < p \leq (1+\varepsilon)Q} \frac{\#\{q \in \mathcal{A}_z \mid p \mid M\}}{p-2} = \sum_{q \in \mathcal{A}_z} \sum_{\underset{p > Q/2}{p \mid M}} \frac{1}{p-2} \ll \frac{\#\mathcal{A}_z}{Q}.\end{equation} Combining \eqref{eq:S1}, \eqref{eq:S2} and \eqref{eq:S3}, and using the lower bound \eqref{eq:mino}, we finally obtain $$\frac{1}{\#\mathcal{A}_z} \sum_{q \in \mathcal{A}_z} \sum_{\underset{p > 2}{p\mid M}} \frac{1}{p-2} \ll \frac{\log z}{z} \to 0$$ as $n \to \infty$ with $\varepsilon$ fixed. This shows that there exists a choice of $q \in \mathcal{A}_z$ such that $\sum_{\underset{p > 2}{p\mid M}} \frac{1}{p-2} = o(1)$, and by \eqref{eq:majo}, $\mathfrak{S}(jM) \leq \mathfrak{S}(j)(1+o(1))$.
\end{proof}

\begin{rmq}
Actually, we see that the proof allows us to work with $\varepsilon(Q) \to 0$ as $n \to \infty$, as long as $\frac{\log \log \log Q}{\log \log Q} = o(\varepsilon(Q))$.\\
\end{rmq}

\noindent\textit{Proof of the lower bound in Theorem \ref{thm:Incond}.}\\

Let $\lambda > 0$, $\varepsilon \in (0, 1)$ and for $n$ large enough, let $q$ be a prime as in Lemma \ref{lem:technique}. Then for $M=q^2+q+1$, we have $$\lambda \frac{N}{\log N} \leq M \leq (1+\varepsilon)^2 \lambda \frac{N}{\log N}(1+o(1)).$$ By Lemma \ref{lem:Singer} and Lemma \ref{lem:crible}, we have \begin{equation} \label{eq:minorappel} S(n) \geq \frac{1}{q+1} \left[\pi(N) - 4 \sum_{\underset{j \text{ even}}{1 \leq j < \frac{N}{M}}} \mathfrak{S}(jM)\frac{N-jM}{(\log(N-jM))^2}(1+o(1)) - \pi(N;M,2)\right].\end{equation} By the prime number theorem, $\pi(N) = \frac{N}{\log N}(1+o(1))$ and by the Brun-Titchmarsh inequality, $\pi(N; M, 2) \ll \frac{N}{\varphi(M) \log(N/M)} \ll \log N$ which is negligible. 

Let $K = \left\lfloor \frac{N}{M} \right\rfloor$. We replace the summation over $1 \leq j < \frac{N}{M}$ by $1 \leq j \leq K$. If $\frac{N}{M}$ is an integer, the additional term coming from $j = K$ is upper bounded by $\pi(M) \ll \frac{N}{(\log N)^2}$ which is negligible. By the choice of $q$ in Lemma \ref{lem:technique}, using the fact that $\log(N-jM) = \log N + \log\left(1 - \frac{jM}{N}\right) = \log(N) + O(\log \log N)$ uniformly in $j \in \llbracket 1, K\llbracket$ and writing $N-jM = M(K-j) + O(M)$, we obtain \begin{equation} \label{eq:sommech} \sum_{\underset{j \text{ even}}{1 \leq j \leq K}} \mathfrak{S}(jM)\frac{N-jM}{(\log(N-jM))^2} \leq \frac{M(1+o(1))}{(\log N)^2} \sum_{1 \leq j \leq K} \mathfrak{S}(j)(K-j).\end{equation}  By \cite[(33) p.10]{BomDav}, we have \begin{equation} \label{eq:Bombieri} \sum_{j \leq x} \mathfrak{S}(j) = x + O((\log x)^2),\end{equation} from which we get \begin{equation} \label{eq:sommefi} \sum_{1 \leq j < K} \mathfrak{S}(j)(K-j) = \sum_{1 \leq k < K} \sum_{1 \leq j \leq k} \mathfrak{S}(j) = \frac{K^2}{2} + O(K(\log K)^2).\end{equation} Thus, we have obtained $$\sum_{\underset{j \text{ even}}{1 \leq j \leq}} \mathfrak{S}(jM)\frac{N-jM}{(\log(N-jM))^2} \leq \frac{N^2(1+o(1))}{2M(\log N)^2} \leq \frac{1}{2\lambda} \frac{N}{\log N}(1+o(1)).$$

Going back to \eqref{eq:minorappel} and using that $\frac{1}{q+1} \geq \frac{(\log N)^{1/2}}{(1+\varepsilon)\lambda^{1/2}N^{1/2}}(1+o(1))$, we obtain $$S(n) \geq \frac{(\log N)^{1/2}}{(1+\varepsilon)\lambda^{1/2} N^{1/2}} \left[\frac{N}{\log N}\left(1 - \frac{2}{\lambda(1+\varepsilon)^2}\right)\right](1+o(1))$$ and since $n = \frac{N}{\log N}(1+o(1))$, we finally have \begin{equation} \label{eq:finale} S(n) \geq \frac{1}{(1+\varepsilon)\lambda^{1/2}}\left(1 - \frac{2}{\lambda}\right)\sqrt{n}(1+o(1)).\end{equation} Picking $\lambda = 6$, which maximizes the quantity $\frac{1}{\lambda^{1/2}} - \frac{2}{\lambda^{3/2}}$, and letting $\varepsilon \to 0$ finishes the proof. \hfill \qedsymbol

\section{Conditional lower bounds}

As remarked above, a straightforward way of improving the lower bound in Theorem \ref{thm:Incond} is to improve on the constant $4$ in \eqref{eq:Selberg}, obtained using Selberg's sieve in \cite[Chapter 3]{HalRic}. For general $h$, the corresponding constant is related to the level of distribution of primes. 

\begin{defi}
We say $\theta \in [0, 1]$ is an exponent of distribution of the primes if, for any $A > 0$, $$\sum_{q \leq x^{\theta}} \max_{(a,q)=1} \left|\pi(x;q,a) - \frac{\pi(x)}{\varphi(q)}\right| \ll_{A} \frac{x}{(\log x)^A}.$$
\end{defi}

The Bombieri-Vinogradov theorem provides an exponent of distribution $1/2-\varepsilon$ for any $\varepsilon > 0$, which in turn leads to the constant $4$ in \eqref{eq:Selberg} by letting $\varepsilon \to 0$. More generally, if the primes admit $\theta$ as exponent of distribution, then one obtains the constant $\frac{2}{\theta}$ in \eqref{eq:Selberg} instead of $4$. Since we were unable to find an exact statement of this folklore result (see for instance \cite[p.3]{Lichtman} for $h=2$) in the literature, we sketch a proof below for completeness.

\begin{lem} \label{lem:opera}
Assume that $\theta \in (0, 1]$ is an exponent of distribution for the primes. Then for $h$ even, we have $$\left|\{p \leq x \mid p+h \text{ is prime}\}\right| \leq \frac{2}{\theta} \mathfrak{S}(h) \frac{x}{(\log x)^2}(1+o(1)),$$ uniformly in $h$, as $x \to \infty$.
\end{lem}

\begin{proof}
We follow the notations of \cite{Opera}. Let $x \geq 2, X = \pi(x) \underset{x \to \infty}{\sim} \frac{x}{\log x}$, $\mathcal{A} = \{p+h \mid p \leq x\}$, for $d \geq 1$, $\mathcal{A}_d = \{n \in \mathcal{A} \mid d \mid n\}$, and $g$ the multiplicative function supported on square-free integers such that for $p$ prime, $g(p) = \frac{1}{p-1}$ if $p \nmid 2h$ and $g(p)=0$ otherwise. In particular, when $d$ is square-free and coprime to $2h$, we have $g(d) = \frac{1}{\varphi(d)}$. Therefore, for $d$ square-free, we can write $$|\mathcal{A}_d| = |\{p \leq x \mid p \equiv -h \mod d\}| = \pi(x;d,-h) = Xg(d) + r_d,$$ with $|r_d| \leq \max_{(a,d)=1} \left|\pi(x;d,a) - \frac{\pi(x)}{\varphi(d)}\right|$.\\

Now, let $$V(z) = \prod_{p < z} (1-g(p)) = \prod_{\underset{p \nmid h}{2 < p < z}} \frac{p-2}{p-1}.$$ Since $\frac{p-2}{p-1} = \frac{p(p-2)}{(p-1)^2} \frac{p-1}{p} = \left(1 - \frac{1}{(p-1)^2}\right) \left(1 - \frac{1}{p}\right)$, we find that $$V(z) = 2\prod_{2 < p < z} \left(1 - \frac{1}{(p-1)^2}\right) \prod_{p < z} \left(1 - \frac{1}{p}\right) \prod_{\underset{p \mid h}{2 < p < z}} \frac{p-1}{p-2} \leq \mathfrak{S}(h) \frac{e^{-\gamma}}{\log z}(1+o(1))$$ uniformly in $h$. 

In particular, $g$ satisfies $\prod_{w \leq p < z} (1-g(p))^{-1} = \frac{V(w)}{V(z)} \ll \frac{\log z}{\log w}$, that is condition \cite[(5.38)]{Opera} with $\kappa=1$.\\

By \cite[Theorem 12.20]{Opera} with $d=1$ (linear sieve), $D=x^{\theta}$, $z = D^{1/2}$ and $s=2$, we have $$S(\mathcal{A}, z) \leq XV(z)(e^{\gamma} + o(1)) + \sum_{d < D} \lambda(d)r_d,$$ where $S(\mathcal{A}, z) = |\{n \in \mathcal{A} \mid (p \nmid 2h \text{ and } p \mid n) \Rightarrow p \leq z\}$ and $|\lambda(d)| \leq 1$. The fact that $\theta$ is an exponent of distribution for the primes implies that $$\left|\sum_{d < D} \lambda(d)r_d\right| \leq \sum_{d < D} r_d \ll \frac{x}{(\log x)^3}$$ for example, while the main term is asymptotic to $$\frac{x}{\log x}\frac{e^{-\gamma} \mathfrak{S}(h)}{\log z} e^{\gamma} = \frac{2}{\theta} \mathfrak{S}(h) \frac{x}{(\log x)^2}.$$ Since $\left|\{p \leq x \mid p+h \text{ is prime}\}\right| \leq S(\mathcal{A}, z) + \pi(z) = S(\mathcal{A}, z) + O(x^{1/2})$, we get the result.
\end{proof}

It is well-known that $1$ isn't an exponent of distribution of the primes (\cite[p.171-172]{Opera}). However, the Elliott-Halberstam conjecture states that the primes should admit $1-\varepsilon$ as exponent of distribution for any $\varepsilon > 0$.

\begin{theorem}
Assume the Elliott-Halberstam conjecture. Then we have $$S(n) \geq c\sqrt{n}(1+o(1))$$ as $n \to \infty$, where $c = \frac{2}{3}\frac{1}{\sqrt{3}} \approx 0.384\dots$
\end{theorem}

Note that the constant obtained here is twice the constant $\frac{1}{3\sqrt{3}}$ obtained by the authors in \cite{BailleulRiblet} that can be applied to any set of $n$ integers. We do not have a conceptual interpretation of this fact.

\begin{proof}
We follow exactly the same steps as in the proof of the lower bound in Theorem \ref{thm:Incond}. Replacing \eqref{eq:Selberg} by the result of Lemma \ref{lem:opera}, we obtain as in \eqref{eq:finale} that $$S(n) \geq \left(\frac{1}{(1+\varepsilon)\lambda^{1/2}} - \frac{1}{\lambda^{3/2}(1+\varepsilon)^3}\right) \sqrt n(1+o(1)).$$ Choosing $\lambda = 3$ and letting $\varepsilon \to 0$ proves the result.
\end{proof}

The best constant one may expect in \eqref{eq:Selberg} is $1$, according to the Hardy-Littlewood prime pairs conjecture. Indeed, the conjectured asymptotic is  $$\left|\{p \leq x \mid p+h \text{ is prime}\}\right| = \mathfrak{S}(h) \frac{x}{(\log x)^2}(1+o(1))$$ as $x \to \infty$, where $\mathfrak{S}(h)$ is defined in \eqref{eq:paires} (see \cite{Sound} for the heuristic behind this). However, this is for fixed $h$ and we will require some uniformity in $h$. Inspired by the uniformity assumed in \cite[Theorem 3]{MonSound}, we formulate the following:

\begin{conj}[Uniform Hardy-Littlewood for prime pairs] \label{conj:HLpaire}
Let $L > 0$. Then, $$\left|\{p \leq x \mid p+h \text{ is prime}\}\right| = \mathfrak{S}(h) \frac{x}{(\log x)^2} (1+o_L(1))$$ as $x \to \infty$ and where $h$ is an even number such that $2 \leq h \leq Lx$.
\end{conj}

\begin{rmq}
The range $2 \leq h \leq Lx$ makes it so this conjectured asymptotic is compatible with the unconditional upper bound \eqref{eq:Selberg}. This would break down if we allowed $h$ to be as large as $x^{1+\varepsilon}$ for some fixed $\varepsilon > 0$. We also remark that some care has to be taken to formulate such a uniform version of this conjecture when allowing $h$ to be negative. Indeed, from \eqref{eq:Selberg}, we have $|\{p \leq x \mid p + 4x \text{ is prime}\}| \leq 4\mathfrak{S}(4x) \frac{x}{(\log x)^2}(1+o(1))$ as $x \to \infty$. But we also have $|\{p \leq x \mid p + 4x \text{ is prime}\}| = |\{p \leq 5x \mid p-4x \text{ is prime}\}|$ and the previous upper bound is incompatible with the asymptotic $\mathfrak{S}(-4x) \frac{5x}{(\log(5x))^2}$ (note that $\mathfrak{S}(-h) = \mathfrak{S}(h)$). 
\end{rmq}

\begin{theorem} \label{thm:HLpaire}
Assume Conjecture \ref{conj:HLpaire}. Then for any $c < \left(\frac{2}{3}\right)^{3/2} \approx 0.544\dots$, we have $$S(n) \geq c\sqrt{n}(1+o(1))$$ as $n \to \infty$.
\end{theorem}

\begin{proof}
This works almost exactly as before, improving the constant $4$ in \eqref{eq:Selberg} to $1$. There is however some subtlety in that, in the proof of Lemma \ref{lem:crible}, we consider quantities of the form $|\{p \leq N-jM \mid p+jM \text{ is prime}\}|$ and the shift $jM$ might be large compared to $N-jM$.\\

Throughout the proof, every $o(1)$ means as $n$ (and therefore, $N$ and $M$) goes to $\infty$. Let $\lambda > 0$ be fixed, $L > 0, \varepsilon \in (0, 1)$ and write $K = \left \lfloor \frac{N}{M} \right \rfloor$. We are in the same setup as in the proof of Theorem \ref{thm:Incond}. In particular, we assume $M$ has been chosen as in \ref{lem:technique} so that $M \asymp \lambda \frac{N}{\log N}$ and $\log M = \log N(1+o(1))$ for a fixed $\lambda$. We split the summation in Lemma \ref{lem:crible} according to if $jM$ is smaller or larger than $L(N-jM)$, that is if $j$ is smaller or larger than $\frac{LK}{L+1}$.\\

On the one hand, Conjecture \eqref{conj:HLpaire} gives \begin{align*}&\sum_{\underset{j \text{ even}}{1 \leq j \leq \frac{LK}{L+1}}} |\{p \leq N - jM \mid p+jM \text{ is prime}\}|\\ 
&= \sum_{1 \leq j \leq \frac{LK}{L+1}} \mathfrak{S}(jM) \frac{N-jM}{(\log(N-jM))^2} (1+o_L(1)).\end{align*} As in the proof of Theorem \ref{thm:Incond}, and upper bounding by the sum over $1 \leq j \leq K$, we obtain $$\sum_{1 \leq j \leq \frac{LK}{L+1}} |\{p \leq N - jM \mid p+jM \text{ is prime}\}| \leq \frac{1}{2} \frac{N}{\log N}(1+o_L(1)).$$

On the other hand, by \cite[Theorem 3.11, p.117]{HalRic}, we have $$\sum_{\frac{LK}{L+1} \leq j \leq K} |\{p \leq N - jM \mid p+jM \text{ is prime}\}| \leq 4 \sum_{\frac{LK}{L+1} \leq j \leq K} \mathfrak{S}(jM) \frac{N-jM}{(\log(N-jM))^2} (1+o(1)).$$

The range of summation implies that $M \leq N-jM \leq \frac{N}{L+1}$, so that \begin{align*}\sum_{\frac{LK}{L+1} \leq j \leq K} |\{p \leq N - jM \mid p+jM \text{ is prime}\}| &\ll \frac{N}{L (\log M)^2} \sum_{\frac{LK}{L+1} \leq j \leq K} \mathfrak{S}(jM)(1+o(1))\\ &\ll \frac{N}{L (\log N)^2} \sum_{\frac{LK}{L+1} \leq j \leq K} \mathfrak{S}(jM)(1+o(1)).\end{align*} Since $M$ has been chosen as in Lemma \ref{lem:technique}, we have $\mathfrak{S}(jM) \leq \mathfrak{S}(j)(1+o(1))$, and by \eqref{eq:Bombieri}, we have $\sum_{\frac{LK}{L+1} \leq j < K} \mathfrak{S}(j) = \frac{K}{L+1} + O((\log K)^2) \ll \frac{\log N}{L} + (\log \log N)^2$ (since $\lambda$ is fixed).\\

Therefore, we have proven that \begin{equation} \label{eq:borneHLp} \sum_{1 \leq j \leq K} |\{p \leq N - jM \mid p+jM \text{ is prime}\}| \leq \frac{1}{2} \frac{N}{\log N}(1+o_L(1)) + \frac{CN}{L^2 \log N} + o\left(\frac{N}{\log N}\right),\end{equation} where $C > 0$ is an absolute constant.\\

As in the proof of Theorem \ref{thm:Incond}, \eqref{eq:borneHLp} and Lemma \ref{lem:crible} yield $$\liminf_{n \to \infty} \frac{S(n)}{\sqrt n} \geq \frac{1}{(1+\varepsilon)\lambda^{1/2}}\left(1 - \frac{1}{2\lambda}\right) + O\left(\frac{1}{L^2}\right).$$ Letting $L \to \infty$, $\varepsilon \to 0$ and choosing $\lambda = 3/2$ (optimizing $\frac{1}{\lambda^{1/2}} - \frac{1}{2\lambda^{3/2}}$) gives the result.
\end{proof}

\begin{rmq} \label{rmq:DJ}
In \cite{Chen}, Chen improved the constant $4$ in \eqref{eq:Selberg} in the case $h=2$ to $3.9171$, beating the parity phenomenon using his switching principle. The best estimate currently known, still in the case $h=2$, is Pascadi's $3.203$ \cite{Pascadi}. To obtain this, Pascadi needs to go beyond the $1/2$ barrier for the exponent of distribution of primes, and therefore needs to sacrifice uniformity in the arithmetic progression, so his method cannot provide a uniform bound in $h$ as in Lemma \ref{lem:opera}. However, Johnston-Trudgian \cite[Proposition 2]{DJ} recently proved that $3.3907$ is admissible uniformly in $h \leq x$. It seems likely this should also hold for $h \ll x$, as Johnston-Trudgian's result relies on Lichtman's \cite[Theorem 1.2]{Lichtman2}, itself relying on \cite[Theorem 1.7]{Lichtman2} that is uniform in the residue up to $x^{1+\varepsilon}$. Under this likely assumption, the method we used to prove Theorem \ref{thm:HLpaire} similarly yields $S(n) \geq c \sqrt n(1+o(1))$ as $n \to \infty$ for any $c < 0.295\dots$, an improvement of around $8\%$ of Theorem \ref{thm:Incond}.\\
\end{rmq}

We end this Section by quoting the following conjectural improvement of Theorem \ref{thm:HLpaire} found using Anthropic's Claude Fable 5.1 AI. If we assume that the Hardy-Littlewood $k$-tuples conjecture holds for non-negative shifts $h_i \leq Lx$, with an error term depending on $k$ and $L$, then we obtain that \begin{equation}
    S(n) \geq c\sqrt{n}(1+o(1)),
\end{equation} where $c \approx 0.638\dots$ maximizes the quantity $\sqrt{\lambda}(1-e^{-1/\lambda})$ over $(0, \infty)$. It can be obtained following the same strategy as in the proof of Theorem \ref{thm:Incond}, with $M=q^2+q+1$ chosen close to $\lambda \frac{N}{\log N}$ but instead of using only the first two terms of the inclusion-exclusion principle as in Lemma \ref{lem:crible}, using every terms, and more precisely, Bonferroni's inequalities. Each term can be estimated using the Hardy-Littlewood asymptotic as long as its shift isn't too large, and a sieve bound allows to show that the terms with large shifts contribute negligibly to the main term. The sums over $k$-tuples of singular series are estimated following a method of Gallagher (\cite{Gal}), showing the Poissonian behaviour of primes in short intervals, which explains the $1-e^{-1/\lambda}$ term above.

\section{Sidon subsets of finite and infinite sets of primes}

\subsection{Sidon subsets of arbitrary finite sets of primes}

In the previous section, we investigated the size of the largest Sidon subset of the first $n$ primes. We now turn to the more general question of arbitrary sets of $n$ primes.

Since any set of primes is in particular a set of integers, \cite{BailleulRiblet} implies that any set of $n$ primes contains a Sidon subset of cardinality at least
$$   \left(\frac{1}{3\sqrt{3}}+o(1)\right)\sqrt{n}.$$
One might expect a better lower bound when restricting the
ambient set to the primes. However, as a consequence of the
Green-Tao theorem \cite{GreenTao2008}, we show that this is not the case. Recall that
$$F_{\mathbb P}(n)=
\min_{\substack{E\subseteq\mathbb P\\ |E|=n}} S(E)
\quad\text{and}\quad
F(n)=
\min_{\substack{E\subseteq\mathbb N\\ |E|=n}} S(E).$$

We have the following result.

\begin{theorem}\label{premiersQuelconques}
    For every positive integer $n$,
     $$   F_{\mathbb{P}}(n)=F(n).$$
\end{theorem}

    \begin{proof}
        Clearly $F_\mathbb{P}(n)\geqslant F(n)$. Now, let $E\subset \mathbb{N}$ be a set of cardinality $n$ such that $S(E)=F(n)$. By applying a translation, we may assume that $\min E=0$. By the Green-Tao theorem \cite{GreenTao2008}, we know that there exists an arithmetic progression $E'$ of length $\text{diam}(E)+1$ consisting entirely of primes. Write
        $$E'=\lbrace a+kb \ \vert \ k\in\{0,\dots,\text{diam}(E)\} \rbrace,$$
        and $E''=a+bE$. If $S''\subseteq E''$ is a Sidon set, $S=(S''-a)/b$ is a Sidon set in $E$, so $S(E'')\leqslant S(E)$. As $E''\subset E'\subset \mathbb{P}$, we have $ F_\mathbb{P}(n)\leqslant S(E'')\leqslant S(E)=F(n)$.
    \end{proof}

    \begin{rmq}
    The above argument is not specific to Sidon sets and applies more generally to any property that is invariant under injective affine transformations. In particular, the same result holds for the extraction
    of $B_2[g]$ subsets, subsets containing no arithmetic progression of length $k$, and, more generally, subsets avoiding non-trivial solutions to translation-invariant systems of homogeneous linear equations.

    However, this approach does not directly allow us to transfer infinite Sidon sets from the integers to the primes while preserving their growth exponent, as in Ruzsa's construction. Indeed, the affine copies provided
    by the Green-Tao theorem are not necessarily compatible with one another, and we have insufficient control over their location within the primes. In Section \ref{sec:Rusza}, we will show that such a transfer is nevertheless possible by means of a different approach.
\end{rmq}

\subsection{Sidon subsets of consecutive primes}

In this section, we investigate the size of the largest Sidon subset of a block of $n$ consecutive primes. Recall that, for any $n\geqslant 1$ and $k\geqslant 1$,
$$  S_k(n)=S(\{p_k,\dots,p_{k+n-1}\}).$$
This problem naturally gives rise to several questions.

\begin{itemize}
    \item How large a Sidon subset can one find in a suitably chosen block of $n$ consecutive primes?
    In other words, what is the value of $\max_{k\geqslant 1} S_k(n)$?
    \item How large a Sidon subset can one always find in an arbitrary block of $n$ consecutive primes?
    That is, what is the value of $\min_{k\geqslant 1} S_k(n)$?
    \item Are these extremal values attained by only
    finitely many blocks, or do they occur infinitely often? More generally, what are the values of
$$        \limsup_{k\to+\infty} S_k(n)
        \quad\text{and}\quad
        \liminf_{k\to+\infty} S_k(n)?$$
\end{itemize}

By Theorem~\ref{premiersQuelconques}, we have the following inequalities:
$$    F(n)=F_{\mathbb{P}}(n)
    \leqslant \min_{k\geqslant 1} S_k(n)
    \leqslant \liminf_{k\to+\infty} S_k(n)
    \leqslant \limsup_{k\to+\infty} S_k(n)
    \leqslant \max_{k\geqslant 1} S_k(n)
    \leqslant n.$$

In \cite{banks}, the authors construct infinitely many runs $(\delta_i)_{i=1}^m$ of consecutive prime gaps with
$$\delta_1+\dots+\delta_{j-1}<\delta_j \quad (2\leqslant j\leqslant m).$$
This yields infinitely many Sidon sets of cardinality $n$
consisting of consecutive primes. Hence,
$$  \limsup_{k\to+\infty} S_k(n) = \max_{k \geqslant 1} S_k(n) = n.$$

The situation is much more delicate when it comes to the limit inferior. Even for $n=3$, it is still unknown whether there exist infinitely many triples of consecutive primes in arithmetic progression (see Erd\H{o}s problem 141 \cite{Erdos141}).
Nevertheless, assuming the Hardy-Littlewood prime tuples conjecture, every admissible finite set of integers has infinitely many translates consisting of consecutive primes; see the remark following \cite[Theorem 2.4]{hajdu}, as well as the proof of this theorem. Recall that a finite set $A$ of integers is admissible if,
for every prime $p$, its reduction modulo $p$ does not cover
the whole of $\Z/p\Z$.\\

Now, let $A$ be any set of $n$ integers and put
$$  Q=\prod_{p\leqslant n}p.$$
For every prime $p\leqslant n$, the set $QA$ occupies only one residue class modulo $p$, while for every prime $p>n$, it occupies at most $n<p$ residue classes. Thus, $QA$ is admissible.

It follows that every finite set of integers has infinitely many affine copies consisting of consecutive primes.

Applying this observation to a set $A$ of cardinality $n$ such that $S(A)=F(n)$, and using the invariance of the Sidon property under injective affine transformations, we obtain
$$   \liminf_{k\to+\infty} S_k(n)= F(n).$$

To summarize, under the prime $k$-tuples conjecture, all the questions raised above are settled, and we have
$$   F(n)=F_{\mathbb{P}}(n)
    =\min_{k\geqslant 1}S_k(n)
    =\liminf_{k\to+\infty}S_k(n)
    \leqslant\limsup_{k\to+\infty}S_k(n)
    =\max_{k\geqslant 1}S_k(n)
    =n.$$
Unconditionally, however, apart from the equality $F(n)=F_{\mathbb{P}}(n)$, only the equalities involving the limit superior and the maximum have been established. As for the minimum, the best upper bound available to us
is the one provided by Theorem \ref{thm:Incond}:
$$   \min_{k\geqslant 1}S_k(n)
    \leq S(n) \leq
    \frac{e^{-\gamma/2}}{(\log\log n)^{1/2}}
    \left(1+o(1)\right)\sqrt{n\log n}.$$

Combining these observations with the results established in
the previous sections, we obtain the following theorem.

\begin{theorem}\label{thm:consecutive}
For every positive integer $n$, we have
$$
F(n)=F_{\mathbb P}(n)
\leqslant \min_{k\geqslant 1}S_k(n)
\leqslant \liminf_{k\to+\infty}S_k(n)
\leqslant \limsup_{k\to+\infty}S_k(n)
=\max_{k\geqslant 1}S_k(n)=n.
$$
Moreover, as $n\to+\infty$, we have the following bounds:
\begin{itemize}
    \item Unconditionally,
    $$
    \left(\frac{1}{3\sqrt{3}}+o(1)\right)\sqrt n
    \leqslant \min_{k\geqslant 1}S_k(n)
    \leqslant
    \frac{e^{-\gamma/2}+o(1)}{\sqrt{\log\log n}}
    \sqrt{n\log n}.
    $$
    \item Under the Hardy-Littlewood prime $k$-tuples conjecture,
    $$
    \left(\frac{1}{3\sqrt{3}}+o(1)\right)\sqrt n
    \leqslant F(n)
    =\min_{k\geqslant 1}S_k(n)
    =\liminf_{k\to+\infty}S_k(n)
    \leqslant (1+o(1))\sqrt n.
    $$
\end{itemize}
\end{theorem}

\subsection{Infinite Sidon subset in primes}
\label{sec:Rusza}

It is also natural to ask how dense an infinite Sidon set of prime numbers can be. This question was recently raised by Tianyi Ye on MathOverflow \cite{YeMathoverflow}, where he established the existence of an infinite Sidon set $S\subseteq\mathbb{P}$ satisfying
$$\mathcal{S}(x)\gg_{\varepsilon}x^{2/5-\varepsilon}$$
for any \(\varepsilon>0\), and asked whether the exponent $2/5$ could be improved.

Recall that, in the case of the positive integers, Ruzsa \cite{Ruzsa} proved the existence of an infinite Sidon set $A\subseteq\mathbb{N}$ with counting function
$$A(x)=x^{\sqrt{2}-1+o(1)}.$$
An explicit construction achieving the same exponent was later provided by Cilleruelo \cite{Cilleruelo}.

In this section, we prove a more general result showing that the restriction to prime numbers does not entail any loss in the exponent of the counting function. More precisely, we prove the following result:
\begin{theorem}\label{infini}
    Let $A\subseteq\mathbb{N}$ be an infinite Sidon set, there exists a Sidon set $\mathcal{S}\subseteq\mathbb{P}$ such that
$$\liminf_{x\to+\infty}\frac{\log \mathcal{S}(x)}{\log x}
=\liminf_{x\to+\infty}\frac{\log A(x)}{\log x}.$$
\end{theorem}
As an immediate consequence, we obtain the existence of an infinite Sidon set $\mathcal{S}\subseteq\mathbb{P}$ satisfying
$$\mathcal{S}(x)=x^{\sqrt{2}-1+o(1)},$$
thus improving upon Ye's lower bound. Moreover, our result shows that Erd\H{o}s's conjecture on the density of infinite Sidon sets in the integers is equivalent to its analogue in the prime numbers.

\begin{proof}[Proof of Theorem \ref{infini}]
Let us first explain the overall strategy. We split the set $A$ into successive blocks and translate each block to the beginning of the next one, in such a way that we can extract a large subset of primes from the union of the translated blocks. The main difficulty is to ensure that the Sidon property is preserved when translating different blocks by different integers. We will first explain how to choose the translations in order to deal with this problem, and then use the prime number theorem in arithmetic progressions to obtain sufficiently many primes. We leave the choice of the parameters open for the moment and collect the conditions they have to satisfy throughout the proof.

Throughout this proof, $E(x)$ denotes the counting function of a set $E$. Let $(X_k)_{k\geq 0}$ be a strictly increasing sequence of nonnegative integers with $X_0=0$ and, for $k\geq 1$, let
$$A_k=A\cap ]X_{k-1},X_k] \ \text{ the $k$-th block}.$$
We will look for a translation $t_k$ of the $k$-th block in the interval $[X_k,2X_k]$. In particular, we have
$$A_k+t_k\subset [X_k,3X_k].$$

\begin{center}
\begin{tikzpicture}[x=0.46cm,y=1cm,>=latex]
    \def\Xa{0.6}
    \def\Xb{2.8}
    \def\Xc{9.2}
    \def\Xd{29}
    \draw[->,thick] (0,2.5) -- (30.4,2.5);
    \draw[->,thick] (0,0) -- (30.4,0);
    \foreach \x/\lab in
        {\Xa/X_1,\Xb/X_2,\Xc/X_3,\Xd/X_4}
    {
        \draw[gray!50,dashed] (\x,0) -- (\x,2.5);
        \draw[thick] (\x,2.35) -- (\x,2.65);
        \draw[thick] (\x,-0.15) -- (\x,0.15);
        \draw[thick] (0,-0.15) -- (0,0.15);
        \draw[thick] (0,2.35) -- (0,2.65);
        \node[above] at (\x,2.6) {$\lab$};
    }
    \draw[red,very thick] (0,2.5) -- (\Xa,2.5);
    \draw[blue,very thick] (\Xa,2.5) -- (\Xb,2.5);
    \draw[green!60!black,very thick]
        (\Xb,2.5) -- (\Xc,2.5);
    \node[red,below] at (0.3,2.4) {$A_1$};
    \node[blue,below] at (1.7,2.4) {$A_2$};
    \node[green!60!black,below] at (6,2.4) {$A_3$};
    \node[purple,below] at (19.1,2.4) {$A_4$};
    \draw[red,very thick] (0.7,0) -- (1.3,0);
    \draw[blue,very thick] (3.1,0) -- (5.3,0);
     \draw[purple,very thick] (9.2,2.5) -- (29,2.5);
    \draw[green!60!black,very thick]
        (10.2,0) -- (16.6,0);
    \node[red,below] at (1, 0) {$A_1+t_1$};
    \node[blue,below] at (4.6,0) {$A_2+t_2$};
    \node[green!60!black,below] at (13.4,0)
        {$A_3+t_3$};
    \draw[->,thick,red]
        (0.3,1.9) to[out=-90,in=90] (1,0.15);
   \draw[->,thick,blue]
        (1.7,1.9) to[out=-90,in=90] (4.2,0.15);
   \draw[->,thick,green!60!black]
        (6,1.9) to[out=-90,in=90] (13.4,0.15);
          \draw[->,thick,purple]
        (19.1,1.9) to[out=-90,in=130] (30,0.35);
        \draw[thick, red] (0.7,-0.1) -- (0.7,0.1);
        \draw[thick, red] (1.3,-0.1) -- (1.3,0.1);
          \draw[thick, blue] (3.1,-0.1) -- (3.1,0.1);
        \draw[thick, blue] (5.3,-0.1) -- (5.3,0.1);
          \draw[thick, green!60!black] (16.6,-0.1) -- (16.6,0.1);
        \draw[thick, green!60!black] (10.2,-0.1) -- (10.2,0.1);
\end{tikzpicture}
\end{center}
We want the blocks to be sufficiently large to allow enough flexibility in the choice of translations, thereby enabling us to obtain many primes. However, if the blocks are too large, we will lose too much in terms of density. We will make these constraints precise later in order to determine the appropriate order of magnitude for the size of the blocks.

\medskip

\noindent\textit{I) \underline{Preserving the Sidon property}:} 

\medskip

Suppose that we have an equality of the form
$$x+y=z+w,$$
where $x\in A_i+t_i$, $y\in A_j+t_j$, $z\in A_\ell+t_\ell$ and $w\in A_m+t_m$, with $i\leq j$ and $\ell\leq m$. Then
$$x+y\in [X_j,6X_j] \quad\text{and}\quad z+w\in [X_m,6X_m].$$
Thus, in order to identify the blocks containing the largest elements of the two sums, it suffices to impose our first condition on $(X_k)$:
\begin{equation}\label{eq:infini-separation}
    X_{k+1}>6X_k \quad\text{for all } k\geq 1.
\end{equation}
Under this condition, the intervals $[X_k,6X_k]$ are pairwise disjoint, and hence $j=m$.

It remains to show that $i=\ell$. The idea is to impose successive divisibility conditions on the elements of the translated blocks. One could ask that every element of the $k$-th translated block be divisible by $2^k$ but not by $2^{k+1}$. However, since we want these elements to be primes, we impose this condition not on the elements themselves, but on those minus one. Of course, we cannot expect this to hold for all the elements of $A_k$, so we first extract a subset of $A_k$.

Put $m_k=2^{k+1}$ and let $r_k$ be a residue class modulo $m_k$ containing the largest number of elements of $A_k$. We define
$$B_k=\{a\in A_k\mid a\equiv r_k\mod m_k\}.$$
By the pigeonhole principle, we have
\begin{equation}\label{eq:infini-extraction}
    |B_k|\geq\frac{|A_k|}{m_k}.
\end{equation}
We will thus require our translations to satisfy
\begin{equation}\label{eq:infini-translation}
    t_k\equiv 1+2^k-r_k\mod m_k,
\end{equation}
so that every element of $B_k+t_k$ is congruent to $1+2^k$ modulo $2^{k+1}$.

Consider now an equality $x+y=z+w$ as above, with the additional assumption that the four elements belong to the corresponding translated subsets $B_i+t_i$, $B_j+t_j$, $B_\ell+t_\ell$ and $B_m+t_m$. We already know that $j=m$. If $i\neq\ell$, we may assume without loss of generality that $i<\ell$, so that $i<\ell\leq m=j$. Reducing the equality
$$ (x-1)+(y-1)=(z-1)+(w-1)$$
modulo $2^{i+1}$ and using \eqref{eq:infini-translation}, we obtain $2^i\equiv 0\mod 2^{i+1}$, a contradiction. Therefore, $i=\ell$ and $j=m$. We can now subtract $t_i+t_j$ from both sides of the equality and use the Sidon property of $A$. As the blocks $A_k$ are pairwise disjoint, this yields $\{x,y\}=\{z,w\}$. Thus, any choice of the translations as above yields a Sidon set, even if some blocks are omitted.

\medskip

\noindent\textit{II) \underline{Extracting primes from the translated blocks}:}

\medskip

We now need to choose the translations satisfying \eqref{eq:infini-translation} in such a way that each translated block contains sufficiently many primes. Note that $1+2^k$ is coprime to $m_k$, which is precisely why we added one in \eqref{eq:infini-translation}.

Let
$$T_k=\{t\in [X_k,2X_k]\cap\Z\mid t\equiv 1+2^k-r_k\mod m_k\}.$$
Provided that $m_k=o(X_k)$, we have $|T_k|\sim X_k/m_k$. For each $b\in B_k$, the elements $b+t$, as $t$ runs through $T_k$, are precisely the integers congruent to $1+2^k$ modulo $m_k$ in the interval $[X_k+b,2X_k+b]$. We would thus like to apply the prime number theorem in arithmetic progressions uniformly in $b$.

The fact that the modulus $m_k$ grows with $k$ requires some care. Since $m_k$ is a power of two, the possible exceptional zero term in the prime number theorem in arithmetic progressions can be absorbed into the error term. Indeed, every real non-principal character modulo a power of two is induced by a primitive character of conductor $4$ or $8$, so the possible real zeros involved are uniformly bounded away from $1$. It follows from \cite[Corollary 11.20]{MontgomeryVaughan} that, for some absolute constant $c>0$,
$$\pi(x;q,a)=\frac{\operatorname{Li}(x)}{\varphi(q)}+O\left(xe^{-c\sqrt{\log x}}\right),$$
uniformly for $q$ a power of two and residue classes $a$ coprime to $q$. Note, that this uniformity also follows from the recent claim of proof of the Generalized Riemann Hypothesis by Alpöge/Claude.

As $0<b\leq X_k$, applying this estimate at the two endpoints of $[X_k+b,2X_k+b]$ yields, uniformly for $b\in B_k$,
\begin{align*}
    |\{t\in T_k\mid b+t\in\mathbb{P}\}|
    &=\frac{1}{\varphi(m_k)}\int_{X_k+b}^{2X_k+b}\frac{\dd u}{\log u}
    +O\left(X_ke^{-c\sqrt{\log X_k}}\right)\\
    &=\frac{X_k}{\varphi(m_k)\log X_k}(1+o(1))
    +O\left(X_ke^{-c\sqrt{\log X_k}}\right).
\end{align*}
In order for the latter error term to be negligible, we need
$$\varphi(m_k)\log X_k\,e^{-c\sqrt{\log X_k}}=o(1).$$
Since $\varphi(m_k)=2^k$, a sufficient condition for this to hold, independently of the value of $c$, is
\begin{equation}\label{eq:infini-pnt}
    k^2=o(\log X_k).
\end{equation}
Note that this also implies $m_k=o(X_k)$.

We now average over all the possible translations. Under the above conditions, we have
\begin{align*}
    \frac{1}{|T_k|}\sum_{t\in T_k}|(B_k+t)\cap\mathbb{P}|
    &=\frac{1}{|T_k|}\sum_{b\in B_k}|\{t\in T_k\mid b+t\in\mathbb{P}\}|\\
    &=\frac{|B_k|m_k}{\varphi(m_k)\log X_k}(1+o(1))\\
    &=\frac{2|B_k|}{\log X_k}(1+o(1)).
\end{align*}
Consequently, by \eqref{eq:infini-extraction}, for each sufficiently large $k$ there exists $t_k\in T_k$ such that the set $\mathcal S_k=(B_k+t_k)\cap\mathbb P$ satisfies
\begin{equation}\label{eq:infini-card}
    |\mathcal S_k|\geq\frac{|A_k|}{2^k\log X_k}(1+o(1)).
\end{equation}
For a sufficiently large integer $k_0$, the set
$$\mathcal{S}=\bigcup_{k\geq k_0}\mathcal S_k$$
is then a Sidon subset of $\mathbb P$ by the first part of the proof. Moreover, it is infinite, since infinitely many of the blocks $A_k$ are nonempty and \eqref{eq:infini-card} ensures that the corresponding sets $\mathcal S_k$ are nonempty for $k\geq k_0$.

\medskip

\noindent\textit{III) \underline{Preserving the growth exponent}.} 

\medskip

It remains to choose the sequence $(X_k)$ so that the loss in cardinality incurred in each block does not affect the growth exponent of the counting function. Put $C_0=A(X_{k_0-1})$. By \eqref{eq:infini-card} and the fact that $\mathcal S_j\subset [X_j,3X_j]$, we have
$$S(3X_k)\geq\sum_{j=k_0}^k|\mathcal S_j|
\gg\sum_{j=k_0}^k\frac{|A_j|}{2^j\log X_j}
\geq\frac{A(X_k)-C_0}{2^k\log X_k}.$$
In order to ensure that the factor $2^k\log X_k$ in the denominator does not affect the exponent, we require $k=o(\log X_k)$, which is already implied by \eqref{eq:infini-pnt}. Moreover, as the above inequality only holds along the sequence $(3X_k)$, we need to impose one last condition:
\begin{equation}\label{eq:infini-density}
    \frac{\log X_{k+1}}{\log X_k}\longrightarrow 1
    \quad\text{as } k\to+\infty.
\end{equation}

We can now fix our parameters. All three conditions \eqref{eq:infini-separation}, \eqref{eq:infini-pnt} and \eqref{eq:infini-density} are satisfied by the choice
$$X_k=2^{k^3} \quad (k\geq 1).$$
In particular, $2^k\log X_k=X_k^{o(1)}$. If $3X_k\leq x<3X_{k+1}$, we deduce from the above lower bound that
$$\frac{\log \mathcal{S}(x)}{\log x}
\geq\frac{\log(A(X_k)-C_0)-o(\log X_k)}{\log x}.$$
Since $\log x\sim\log X_k$ and $A(X_k)\to+\infty$, this gives
$$\liminf_{x\to+\infty}\frac{\log \mathcal{S}(x)}{\log x}
\geq\liminf_{x\to+\infty}\frac{\log A(x)}{\log x}.$$
Finally, every element of $\mathcal{S}$ is obtained from a distinct element of $A$ by a positive translation, so that $\mathcal{S}(x)\leq A(x)$ for every $x$. This gives the reverse inequality and finishes the proof.
\end{proof}

The construction also ensures that $\mathcal{S}(x)\leq A(x)$ for every $x$. In particular, if $A(x)=x^{\alpha+o(1)}$, then $\mathcal{S}(x)=x^{\alpha+o(1)}$.

\medskip

\begin{rmq}
The above proof extends immediately to $B_2[g]$ sets (that is, sets for which the equation $x+y=k$ has at most $g$ solutions with $x\leq y$, for every integer $k$).
Indeed, for a fixed integer $n$, the preceding arguments
show that all representations of $n$ as a sum of two
elements of $S$ involve the same pair of blocks $(i,j)$.
Thus, by subtracting the corresponding translations,
each representation of $n$ in $S$ yields a distinct
representation of $n-t_i-t_j$ as a sum of two elements
of $A$.

If $A$ is a $B_2[g]$ set, there are at most $g$ such
unordered representations. Consequently, $S$ is also
a $B_2[g]$ set. Hence, Theorem \ref{infini} remains valid
when replacing Sidon sets by $B_2[g]$ sets, for any
positive integer $g$.

However, a direct extension to $B_h$ sets for $h\geqslant 3$
is not immediate, since identifying the smallest and the
largest block indices is no longer sufficient to identify
all the blocks involved in a sum.
\end{rmq}

\section*{AI disclosure}

Anthropic's Claude Fable 5.1 AI was used in the exploratory phase of this work. In particular, it found the bound discussed at the end of Section 3 using the general Hardy-Littlewood $k$-tuples conjecture. The paper was entirely written by the authors, who claim full responsability for the results contained therein.

\printbibliography

@book {HalRic,
    AUTHOR = {Halberstam, H. and Richert, H.-E.},
     TITLE = {Sieve methods},
    SERIES = {London Mathematical Society Monographs},
    VOLUME = {No. 4},
 PUBLISHER = {Academic Press [Harcourt Brace Jovanovich, Publishers],
              London-New York},
      YEAR = {1974},
     PAGES = {xiv+364 pp. (loose errata)}
}

@article {BomDav,
    AUTHOR = {Bombieri, E. and Davenport, H.},
     TITLE = {Small differences between prime numbers},
   JOURNAL = {Proc. Roy. Soc. London Ser. A},
  FJOURNAL = {Proceedings of the Royal Society. London. Series A.
              Mathematical, Physical and Engineering Sciences},
    VOLUME = {293},
      YEAR = {1966},
     PAGES = {1--18}
}

@article{banks,
author = {Banks, W. and Freiberg, T. and Turnage-Butterbaugh, C.},
year = {2013},
month = {11},
pages = {261-266},
title = {Consecutive primes in tuples},
volume = {167},
journal = {Acta Arithmetica}
}

@article {Lichtman,
    AUTHOR = {Lichtman, Jared Duker},
     TITLE = {A modification of the linear sieve, and the count of twin
              primes},
   JOURNAL = {Algebra Number Theory},
  FJOURNAL = {Algebra \& Number Theory},
    VOLUME = {19},
      YEAR = {2025},
    NUMBER = {1},
     PAGES = {1--38}
}

@book {Opera,
    AUTHOR = {Friedlander, John and Iwaniec, Henryk},
     TITLE = {Opera de cribro},
    SERIES = {American Mathematical Society Colloquium Publications},
    VOLUME = {57},
 PUBLISHER = {American Mathematical Society, Providence, RI},
      YEAR = {2010},
     PAGES = {xx+527}
}

@incollection {Sound,
    AUTHOR = {Soundararajan, K.},
     TITLE = {The distribution of prime numbers},
 BOOKTITLE = {Equidistribution in number theory, an introduction},
    SERIES = {NATO Sci. Ser. II Math. Phys. Chem.},
    VOLUME = {237},
     PAGES = {59--83},
 PUBLISHER = {Springer, Dordrecht},
      YEAR = {2007}
}

@article {MonSound,
    AUTHOR = {Montgomery, Hugh L. and Soundararajan, K.},
     TITLE = {Primes in short intervals},
   JOURNAL = {Comm. Math. Phys.},
  FJOURNAL = {Communications in Mathematical Physics},
    VOLUME = {252},
      YEAR = {2004},
    NUMBER = {1-3},
     PAGES = {589--617}
}

@article {Chen,
    AUTHOR = {Chen, Jing Run},
     TITLE = {On the {G}oldbach's problem and the sieve methods},
   JOURNAL = {Sci. Sinica},
  FJOURNAL = {Scientia Sinica. Zhongguo Kexue},
    VOLUME = {21},
      YEAR = {1978},
    NUMBER = {6},
     PAGES = {701--739}
}

@MISC {YeMathoverflow,
    TITLE = {On Sidon Sets of Primes},
    AUTHOR = {T. Ye},
    HOWPUBLISHED = {MathOverflow},
%    NOTE = {URL:https://mathoverflow.net/q/518055 (version: 2026-11-21)},
%    EPRINT = {https://mathoverflow.net/q/518055},
    URL = {https://mathoverflow.net/q/518055}
}

@article{BailleulRiblet,
    author  = {Bailleul, A. and Riblet, R.},
    title   = {On the largest Sidon subset in a finite subset of
               $\mathbb{R}^N$},
    journal = {European Journal of Combinatorics},
    volume  = {139},
    pages   = {104443},
    year    = {2027},
%    doi     = {10.1016/j.ejc.2026.104443}
}

@article{GreenTao2008,
    author  = {Green, B. and Tao, T.},
    title   = {The primes contain arbitrarily long arithmetic progressions},
    journal = {Annals of Mathematics},
    volume  = {167},
    number  = {2},
    pages   = {481--547},
    year    = {2008},
%    doi     = {10.4007/annals.2008.167.481}
}

@misc{Pascadi,
    author = {Pascadi, A.},
    title = {On the exponents of distribution of primes and smooth numbers},
    year = {2025},
    eprint = {2505.00653},
    archivePrefix = {arXiv},
    primaryClass = {math.NT}
}

@misc{DJ,
    author = {Johnston, D. R. and Trudgian, T.},
    title = {An update on the Linnik–Goldbach problem},
    year = {2026},
    eprint = {2605.17825},
    archivePrefix = {arXiv},
    primaryClass = {math.NT}
}

@misc{Lichtman2,
    author = {Lichtman, J.},
    title = {Primes in arithmetic progressions to large moduli, and Goldbach beyond the square-root barrier},
    year = {2023},
    eprint = {2309.08522},
    archivePrefix = {arXiv},
    primaryClass = {math.NT}
}

@article {Gal,
    AUTHOR = {Gallagher, P. X.},
     TITLE = {On the distribution of primes in short intervals},
   JOURNAL = {Mathematika},
  FJOURNAL = {Mathematika. A Journal of Pure and Applied Mathematics},
    VOLUME = {23},
      YEAR = {1976},
    NUMBER = {1},
     PAGES = {4--9}
}

@misc{CarterOBryantTao,
    author = {Carter, D. and O'Bryant, K. and Tao, T.},
    title = {On the diameter and distribution of Sidon sets},
    year = {2026},
    eprint = {2610.36207},
    archivePrefix = {arXiv},
    primaryClass = {math.CO}
}

@article{AlonErdos,
    author = {Alon, N. and Erd\H{o}s, P.},
    title = {An application of graph theory to additive
             number theory},
    journal = {European J. Combin.},
    volume = {6},
    number = {3},
    year = {1985},
    pages = {201--203}
}

@misc{Erdos324,
    author = {Bloom, T. F.},
    title = {Erd{\H{o}}s Problems, Problem 324},
    url = {https://www.erdosproblems.com/324}
}

@misc{Soltanmurat,
    author = {Soltanmurat, A.},
    title = {Sidon sets},
    year = {2025},
    url = {https://math-projects.elte.hu/media/works/409/report/Sidon_sets.pdf}
}

@misc{CrootMaoPohoataShefferYip,
    author = {Croot, E. and Mao, J. and Pohoata, C.
              and Sheffer, A. and Yip, C. H.},
    title = {A combinatorial large sieve for Sidon sets,
             distances, and norm forms},
    year = {2026},
    eprint = {2606.17487},
    archivePrefix = {arXiv},
    primaryClass = {math.CO}
}

@misc{Erdos141,
    author = {Bloom, T. F.},
    title  = {Erd{\H{o}}s Problems},
    note   = {Problem 141},
    url    = {https://www.erdosproblems.com/141}
}

@book{MontgomeryVaughan,
    author    = {Montgomery, H. L. and Vaughan, R. C.},
    title     = {Multiplicative Number Theory I: Classical Theory},
    series    = {Cambridge Studies in Advanced Mathematics},
    volume    = {97},
    publisher = {Cambridge University Press},
    year      = {2007}
}

@article{hajdu,
title = {On generalizations of problems of Recaman and Pomerance},
journal = {Journal of Number Theory},
volume = {162},
pages = {552-563},
year = {2016},
author = {Hajdu, L. and Saradha, N.}
}

@book {HalberstamRoth,
    AUTHOR = {Halberstam, H. and Roth, K. F.},
     TITLE = {Sequences},
   EDITION = {Second},
 PUBLISHER = {Springer-Verlag, New York-Berlin},
      YEAR = {1983},
     PAGES = {xviii+292},
}

@article {AjtaiKomlosSzemeredi,
    AUTHOR = {Ajtai, M. and Koml\'os, J. and Szemer\'edi, E.},
     TITLE = {A dense infinite {S}idon sequence},
   JOURNAL = {European J. Combin.},
  FJOURNAL = {European Journal of Combinatorics},
    VOLUME = {2},
      YEAR = {1981},
    NUMBER = {1},
     PAGES = {1--11},
}

@article {Ruzsa,
    AUTHOR = {Ruzsa, I. Z.},
     TITLE = {An infinite {S}idon sequence},
   JOURNAL = {J. Number Theory},
  FJOURNAL = {Journal of Number Theory},
    VOLUME = {68},
      YEAR = {1998},
    NUMBER = {1},
     PAGES = {63--71},
}

@article {Cilleruelo,
    AUTHOR = {Cilleruelo, J.},
     TITLE = {Infinite {S}idon sequences},
   JOURNAL = {Adv. Math.},
  FJOURNAL = {Advances in Mathematics},
    VOLUME = {255},
      YEAR = {2014},
     PAGES = {474--486},
}

@article {Singer,
    AUTHOR = {Singer, J.},
     TITLE = {A theorem in finite projective geometry and some applications
              to number theory},
   JOURNAL = {Trans. Amer. Math. Soc.},
  FJOURNAL = {Transactions of the American Mathematical Society},
    VOLUME = {43},
      YEAR = {1938},
    NUMBER = {3},
     PAGES = {377--385},
}

@article {OBryant,
    AUTHOR = {O'Bryant, K.},
     TITLE = {A complete annotated bibliography of work related to {S}idon
              sequences},
   JOURNAL = {Electron. J. Combin.},
  FJOURNAL = {Electronic Journal of Combinatorics},
    VOLUME = {DS11},
      YEAR = {2004},
     PAGES = {39},
}

@article {OBryantCarterHunter,
    AUTHOR = {Careter, D. and Hunter, Z. and O'Bryant, K.},
     TITLE = {On the diameter of finite Sidon sets},
   JOURNAL = {Acta. Math. Hungar.},
 % FJOURNAL = {Electronic Journal of Combinatorics},
    VOLUME = {175},
      YEAR = {2025},
     PAGES = {108-126},
}

@article {Robin,
    AUTHOR = {Riblet, R.},
     TITLE = {Sidon sets in a union of intervals},
   JOURNAL = {Acta. Math. Hungar.},
 % FJOURNAL = {Electronic Journal of Combinatorics},
    VOLUME = {167},
      YEAR = {2022},
     PAGES = {533-547},
}

@article {MianChowla,
    AUTHOR = {Mian, A. and Chowla, S.},
     TITLE = {On the $B_2$-sequences of Sidon},
   JOURNAL = {Proc. Nat. Acad. Sci. India.},
 % FJOURNAL = {Electronic Journal of Combinatorics},
    VOLUME = {14},
      YEAR = {1944},
     PAGES = {3-4},
}

@article {Sulyok,
    AUTHOR = {Koml\'{o}s, J. and Sulyok, M. and Szemeredi, E.},
     TITLE = {Linear problems in combinatorial number theory},
   JOURNAL = {Acta Math. Acad. Sci. Hungar.},
  FJOURNAL = {Acta Mathematica Academiae Scientiarum Hungaricae},
    VOLUME = {26},
      YEAR = {1975},
     PAGES = {113--121},
}

@article {Abbott,
    AUTHOR = {Abbott, H. L.},
     TITLE = {Sidon sets},
   JOURNAL = {Canad. Math. Bull.},
  FJOURNAL = {Canadian Mathematical Bulletin. Bulletin Canadien de
              Math\'{e}matiques},
    VOLUME = {33},
      YEAR = {1990},
    NUMBER = {3},
     PAGES = {335--341},
}

@article {Bose,
    AUTHOR = {Bose, R. C.},
     TITLE = {An affine analogue of {S}inger's theorem},
   JOURNAL = {J. Indian Math. Soc. (N.S.)},
    VOLUME = {6},
      YEAR = {1942},
     PAGES = {1--15},
}

@article {ErdosTuran,
    AUTHOR = {Erd\H{o}s, P. and Tur\'{a}n, P.},
     TITLE = {On a problem of {S}idon in additive number theory, and on some
              related problems},
   JOURNAL = {J. London Math. Soc.},
  FJOURNAL = {Journal of the London Mathematical Society. Second Series},
    VOLUME = {16},
      YEAR = {1941},
     PAGES = {212--215},
}

@article {LefmannThiele,
    AUTHOR = {Lefmann, H. and Thiele, T.},
         TITLE = {Point sets with distinct distances},
   JOURNAL = {Combinatorica},
    VOLUME = {15},
      YEAR = {1995},
     PAGES = {379-408},
}

@article {Lindstrom_ameliore_E-T,
    AUTHOR = {Lindstr\"{o}m, B.},
     TITLE = {An inequality for {$B_{2}$}-sequences},
   JOURNAL = {J. Combinatorial Theory},
  FJOURNAL = {Journal of Combinatorial Theory},
    VOLUME = {6},
      YEAR = {1969},
     PAGES = {211--212},
}

@article {Simon_Sidon,
    AUTHOR = {Sidon, S.},
     TITLE = {Ein {S}atz \"{u}ber trigonometrische {P}olynome und seine
              {A}nwendung in der {T}heorie der {F}ourier-{R}eihen},
   JOURNAL = {Math. Ann.},
  FJOURNAL = {Mathematische Annalen},
    VOLUME = {106},
      YEAR = {1932},
    NUMBER = {1},
     PAGES = {536--539},
}

@article {Chowla,
    AUTHOR = {Chowla, S.},
     TITLE = {Solution of a problem of {E}rd{\H o}s and {T}ur\'{a}n in
              additive-number theory},
   JOURNAL = {Proc. Nat. Acad. Sci. India. Sect. A.},
    VOLUME = {14},
      YEAR = {1944},
     PAGES = {1--2},
}

\end{document}